\documentclass[11pt,letterpaper,reqno]{amsart}

\usepackage{amsmath,amssymb,amsthm}
\usepackage[hmargin=1.12in,vmargin=1.02in]{geometry}
\usepackage{xcolor}
\usepackage[colorlinks=true,linkcolor=blue,citecolor=blue,urlcolor=blue]{hyperref}

\numberwithin{equation}{section}
\theoremstyle{definition}

\newtheorem{theorem}{Theorem}[section]
\newtheorem{corollary}[theorem]{Corollary}
\newtheorem{proposition}[theorem]{Proposition}
\newtheorem{lemma}[theorem]{Lemma}
\newtheorem*{problem}{Problem}

\theoremstyle{remark}
\newtheorem{remark}[theorem]{Remark}

\newcommand{\TT}{\mathbb T}
\newcommand{\RR}{\mathbb R}
\newcommand{\ZZ}{\mathbb Z}

\newcommand{\R}{\mathbb R}

\newcommand{\Q}{\mathbb Q}
\newcommand{\Z}{\mathbb Z}
\newcommand{\N}{\mathbb N}
\newcommand{\T}{\mathbb T}
\newcommand{\PP}{\mathbb P}
\newcommand{\SL}{\mathrm{SL}}
\newcommand{\PSL}{\mathrm{PSL}}

\newcommand{\diag}{\operatorname{diag}}
\newcommand{\avg}[1]{[#1]}
\newcommand{\bk}{\mathbf{k}}
\newcommand{\bl}{\mathbf{l}}

\title[Prevalent opening of subcritical spectral gaps]{Cantor Spectrum for Typical Analytic One-Frequency Schr\"odinger Operators}

\author{Xianzhe Li}
\address{Department of Mathematics, University of California, Berkeley, CA 94720, USA} 
 \email{xianzhe@berkeley.edu}

 \author{Jiangong You}
 \address{
 Chern Institute of Mathematics and LPMC, Nankai University, Tianjin 300071, China} 
 \email{jyou@nankai.edu.cn}

\author{Qi Zhou}
\address{
	Chern Institute of Mathematics and LPMC, Nankai University, Tianjin 300071, China
}
\email{qizhou@nankai.edu.cn}

\date{}

\begin{document}

\begin{abstract}
For each fixed irrational frequency, we prove that the analytic
potentials for which the associated Schr\"odinger operator has Cantor
spectrum form a prevalent and Baire-generic set.  In fact, for a prevalent and Baire-generic set of
potentials, every gap label attained at a subcritical spectral energy
corresponds to an open gap.
\end{abstract}

\maketitle

\section{Introduction}\label{sec:cantor-intro}

For an almost periodic function \(V:\mathbb Z\to\mathbb R\), consider the Schr\"odinger operator
\[
(H_Vu)_n=u_{n+1}+u_{n-1}+V(n)u_n,\qquad n\in\mathbb Z.
\]
Unlike periodic operators, whose spectra consist of finitely many bands, almost periodic operators can have a Cantor spectrum. Since energies outside the spectrum correspond to uniformly hyperbolic Schr\"odinger cocycles \cite{Johnson1986}, Cantor spectrum is equivalent to the density of uniform hyperbolicity in energy.
Cantor spectrum thus describes a dense pattern of dynamically stable regimes, linking spectral geometry to uniform hyperbolicity. A fundamental question at the intersection of spectral theory and dynamical systems is whether this structure is common or occurs only in particular cases.
In his 1982 survey \cite{Simon}, Simon posed the following well-known question:

\begin{problem}[Simon {\cite[Problem 6]{Simon}}]
Prove that a generic one-dimensional almost periodic Schr\"odinger operator has Cantor spectrum. 
\end{problem}

The answer is affirmative for limit-periodic potentials \cite{AvilaLP,Moser,AvronSimon,Chulaevskii}. For quasiperiodic potentials \(V(n)=v(x+n\alpha)\), however, the answer depends on the frequency dimension. The multi-frequency analogue is false in general: Goldstein, Schlag and Voda proved
that for a Diophantine translation of $\TT^2$ and $0<s<1$, the potential
$\lambda(\cos 2\pi x_1+s\cos 2\pi x_2)$ has single interval spectrum for all sufficiently large $\lambda$ \cite{GSV}. 
Avila and Jitomirskaya \cite{AJ1} found a translation of $\TT^2$ for which generic
analytic potentials have an interval spectrum.

Thus we consider the one frequency case. Fix
$\alpha\in\RR\setminus\mathbb Q$ and set
\begin{equation}\label{eq:intro-operator}
 (H_{v,\alpha,x}u)_n
 =u_{n+1}+u_{n-1}+v(x+n\alpha)u_n,\qquad n\in\ZZ.
\end{equation}
For continuous $v$, the spectrum is independent of $x$, and we denote it by
$\Sigma_{v,\alpha}$. Given $h>0$, let $X_h=C_h^\omega(\TT,\RR)$ be the
 Banach space of bounded holomorphic functions on
$\{z\in\mathbb C/\ZZ:|\operatorname{Im}z|<h\}$ that are real on $\TT$,
with the supremum norm on the strip.

We answer Simon's question affirmatively for analytic one-frequency operators, not only topologically but also in the measure-theoretic sense of prevalence. Recall that 
a subset of a Banach space $X$ is {\it shy} if it is
contained in a Borel set $B$ for which there is a compactly supported Borel probability measure $\mu$ on $X$ such that $\mu (B-v_0)=0$  for every $v_0\in X$.
Its complement is called {\it prevalent} \cite{HSY1992}.

\begin{theorem}\label{thm:intro-cantor}
For every irrational \(\alpha\) and every \(h>0\), the set
$\{v\in X_h:\Sigma_{v,\alpha}\text{ is a Cantor set}\}$
is both a dense \(G_\delta\) and a prevalent subset of \(X_h\).
\end{theorem}

As a direct consequence, we answer Simon's question in smooth topology:
\begin{corollary}\label{cor:intro-smooth}
For each irrational $\alpha$ and $k=0,1,2,\ldots,\infty$, the potentials
with Cantor spectrum form a dense $G_\delta$ set in $C^k(\TT,\RR)$.
\end{corollary}

For continuous sampling functions, Avila, Bochi and Damanik proved
generic Cantor spectrum and, subsequently, generic opening of all labelled gaps \cite{ABDcantor,ABDgaps}. 
For smooth cosine-like potentials at large coupling, see \cite{Sinai,WZ}. 
The prevalence statement in Theorem  \ref{thm:intro-cantor} is restricted to the analytic setting: 
the subspace of analytic functions is itself shy in $C^k$.

The starting point of Theorem~\ref{thm:intro-cantor} is the almost Mathieu
operator, with  $v(x)=2\lambda\cos(2\pi x)$. For every irrational frequency and nonzero coupling, its spectrum is a Cantor set; this is the famous Ten Martini Problem \cite{Simon}, finally solved by Avila and Jitomirskaya \cite{AJ10M}. 
The almost Mathieu operator is important as it suggests how to approach
the general one,  the coupling $\lambda$ determines the dynamical regime of the whole spectrum, while for a general analytic potential the regime can vary with the energy. Avila's global theory \cite{Avila2015} makes this
distinction precise through the dynamics of the associated Schr\"odinger
cocycles.
The equation $H_{v,\alpha,x}u=Eu$ gives the transfer matrix
\[
 \binom{u_{n+1}}{u_n}
 =
 S_E^v(x+n\alpha)\binom{u_n}{u_{n-1}},
 \qquad
 S_E^v(z)=
 \begin{pmatrix}
 E-v(z)&-1\\
 1&0
 \end{pmatrix},
\]
where we call $(\alpha,S_E^v)$ the Schr\"odinger cocycle.
Let $L_y(E)$ denote the Lyapunov exponent of the cocycle obtained by
replacing $x$ by $x+iy$.  A spectral energy
is \emph{supercritical} if $L_0(E)>0$, \emph{subcritical} if $L_y(E)=0$
for all sufficiently small $|y|$, and \emph{critical} otherwise.

Avila observed that the slopes of the complexified Lyapunov exponent
\(y\mapsto L_y(E)\) lie in \(2\pi\mathbb Z\), a result known as the
\emph{quantization of acceleration}~\cite{Avila2015}. For the almost
Mathieu operator, the first positive slope as \(y\)
increases from zero is \(2\pi\). Building on quantitative global theory \cite{GJYZ},
Ge, Jitomirskaya, and You~\cite{GJYrobust} called a spectral energy
with this property \emph{Type~I}. They proved that for every irrational
frequency the spectrum is a Cantor set if all spectral energies are
of Type~I. We point out that for each Diophantine frequency, the
potentials whose entire spectrum is of Type~I form neither a generic
nor a prevalent subset of \(X_h\) \cite{LWWZ}; however, it remains open whether
there is an open dense set of potentials \(v\in X_h\) for which the
Type~I energies form a  dense subset of
\(\Sigma_{v,\alpha}\), as conjectured by Ge, Jitomirskaya, and
You~\cite[Conjecture~1(1)]{GJYrobust}.

For general analytic potentials, the spectrum is a Cantor set in the supercritical regime. Goldstein and Schlag \cite{GS} first showed this result for almost every frequency. Ge-Jitomirskaya-You \cite{GJY2026} extended this result to all irrational frequencies. Han-Schlag-Yang \cite{HSYang} provided an independent proof for each fixed Diophantine frequency.   Once we have this, Avila's  global theory \cite{Avila2015} now reduces the
main theorem to the subcritical regime.

\subsection{Subcritical gaps}
To treat the subcritical regime, we show that for a typical potential in $X_h$, no labelled gap collapses at any subcritical energy. Recall that the integrated density of states (IDS) is 
\[
 N_{v,\alpha}(E)=\int_\TT
 \langle\delta_0,\mathbf 1_{(-\infty,E]}(H_{v,\alpha,x})\delta_0\rangle\,dx.
\]
By the Gap Labelling Theorem \cite{BLT,JM82}, every bounded spectral gap has a unique label $\bk\in\Z\setminus\{0\}$ such that $N_{v,\alpha}(E)\equiv\bk\alpha\pmod{\Z}$ on the gap. For each $\bk\in\Z\setminus\{0\}$, define
\[
G_\bk(v,\alpha)=\{E\in\R : N_{v,\alpha}(E)\equiv\bk\alpha\pmod{\Z}\}=[E_\bk^-(v),E_\bk^+(v)],
\]
with gap width $|G_\bk(v,\alpha)|=E_\bk^+(v)-E_\bk^-(v)$.
If $|G_\bk(v,\alpha)|>0$, the interior of $G_\bk(v,\alpha)$ is the open spectral gap of label $\bk$; if $G_\bk(v,\alpha)=\{E_0\}$, we say that $G_\bk(v,\alpha)$ is a \emph{collapsed gap} at $E_0$.
 Cantor spectrum means that gap edges
are dense in the spectrum. The Dry Ten Martini Problem \cite{Simon} asks whether
every allowed label is open.

\begin{theorem}\label{thm:intro-dry}
For every irrational $\alpha$ and $h>0$, a prevalent and dense $G_\delta$ set of potentials $v\in X_h$ has no collapsed gap at any subcritical energy. In particular, if the spectrum of such a potential is globally subcritical, then all its spectral gaps are open.
\end{theorem}

The restriction to typical potentials is essential. Argentieri and
Avila~\cite{AA} constructed a subcritical potential whose spectrum
contains a nondegenerate interval.
For the almost Mathieu operator, non-critical dry Ten Martini problem was  settled by Avila-You-Zhou  \cite{AYZ2024}, the final critical was obtained in  \cite{AYZcrit,BF}. For previous gap-opening results, one can consult \cite{AJ10M,AJAR,CEY,LY,PuigAMO}. 
For Type~I operators, Li, Xu and Zhou proved gap opening
at supercritical regime \cite{LXZ2026}. The subcritical Type~I statement was proved by \cite{GeSub,LiSub}. Thus the subcritical and supercritical regimes behave differently: by Theorem~\ref{thm:intro-dry}, the subcritical Dry Ten Martini property is prevalent in $X_h$ for every irrational frequency, while for each Diophantine frequency the corresponding supercritical property fails to be prevalent. Indeed, Li-Wang-Wang-Zhou~\cite[Theorem~1.2]{LWWZ} exhibited a non-shy set of potentials
in \(X_h\) with infinitely many collapsed gaps at supercritical energies.

For related generic gap-opening results for Jacobi operators and CMV matrices, see \cite{DL,LDZ} and the references therein.

\subsection{Proof of gap opening}

Since the gap labels are countable, it suffices for
Theorem~\ref{thm:intro-dry} to show that a prescribed label $\bk\neq 0$
collapses at a subcritical energy only on a meagre and shy set of
potentials. 
The method depends heavily on the arithmetic property of the frequency. Let \(q_n\) be the continued-fraction denominators of
\(\alpha\), and set
\[
  \beta(\alpha)=\limsup_{n\to\infty}\frac{\log q_{n+1}}{q_n},
\]
which quantifies how Liouvillean the frequency is. 

For Diophantine \(\alpha\) and
sufficiently small analytic \(v\), Eliasson's reducibility theorem
\cite{Eliasson} shows that at the gap edge, the Schr\"odinger cocycle $(\alpha,S_E^v)$ is reducible: 
\[
  B(x+\alpha)^{-1}S_E^v(x)B(x)=\pm P_c,\qquad
  P_c=\begin{pmatrix}1&c\\0&1\end{pmatrix}.
\]
The gap is collapsed if and only if $c=0$. By
Moser-P\"oschel argument \cite{MP1984}, Puig \cite{Puig2006} essentially 
shows that  for each fixed label, each collapsed subcritical gap of \(v\) opens
to first order in every direction outside a closed subspace
of real codimension two, and taking sections along
the countable family yields Theorem \ref{thm:intro-dry}. By Avila's 
 almost reducibility conjecture
\cite{AvilaARC}, this argument applies throughout the subcritical
regime when \(\beta(\alpha)=0\).

 For \(\beta(\alpha)>0\), one has to replace reducibility by quantitative almost reducibility.  We start with the generalized Moser--P\"oschel
argument of Avila-You-Zhou~\cite{AYZ2024} in the form of
Proposition~\ref{lem:shear}.  A parallel proof of this criterion combines monotonicity in energy with
a cone argument to obtain an interval of uniform hyperbolicity, following
an approach developed in~\cite{AYZ2024} and treated in greater detail
in~\cite{LXZ2026}. At a
resonant subcritical energy, quantitative almost reducibility, based on
Avila's solution of almost reducibility conjecture~\cite{avila}, gives normal forms
\[
 B_n(x+\alpha)^{-1}S_E^v(x)B_n(x)
 =\pm\bigl(P_{c_n}+F_n(x)\bigr),
\]
along a sequence of continued-fraction denominators \(q_n\), with
\(\|B_n\|=e^{o(q_n)}\) and \(\|F_n\|\le e^{-\kappa q_n}\). Proposition~\ref{lem:shear} implies that if the parabolic off-diagonal term $c_n$ dominates the
remainder in the normal form, the corresponding gap is open. 
For the almost Mathieu operator, quantitative Aubry duality supplies
the required lower bound of \(\lvert c_n\rvert\)~\cite{AYZ2024}.
For a general potential, applying the same criterion at a collapsed subcritical gap forces $|c_n|$ to be exponentially small, so the normal form is exponentially close to \(\pm I\). We then again apply 
Moser--P\"oschel argument as in \cite{Puig2006}, perturbing \(v\) to \(v+tf\), and average up to frequency \(q_n\).
In the spirit of \cite[Lemma~4.1]{AYZ2024}, there is a sine or cosine
mode \(f_n\) of frequency \(o(q_n)\) such that the averaged first-order term has negative determinant. This opens the gap of
\(v+t f_n\) for all \(\Delta_n^2\le |t|\le\Delta_n\), where
\(\Delta_n=e^{-\varepsilon q_n}\) for some \(\varepsilon>0\).
The  prevalence argument  is also motivated by Li-Wang-Wang-Zhou~\cite{LWWZ}, who
found a non-shy set of potentials with infinitely many collapsed
supercritical gaps. We choose independent uniform sine and cosine
coefficients on exponentially shrinking intervals so that they
have compact support in \(X_h\). Choose a candidate mode and condition on
all other coefficients. Within any interval of length \(\Delta_n\), the
collapsed-gap parameters for which the chosen mode yields the opening estimate
form a set of diameter at most \(\Delta_n^2\). Thus, their conditional probability is
 \(O(\Delta_n)\) whenever the coefficient interval exceeds
 \(\Delta_n\) in width, as it does for frequencies \(o(q_n)\). There are
\(O(q_n)\) candidate modes, and \(\sum_n q_n\Delta_n<\infty\).
Borel–Cantelli therefore excludes the occurrence of infinitely many such scales, as would be necessary for the subcritical gap to collapse.

The potentials with no collapsed subcritical gap form a \(G_\delta\)
subset of \(X_h\), thus prevalence already implies Baire genericity.
Section \ref{soft} also gives a direct proof of density, inspired by the
fibered Anosov--Katok construction of Karaliolios, Xu, and
Zhou~\cite{KXZ2024}. At a collapsed subcritical gap, we perturb the resonant normal form of Theorem~\ref{thm:normal} to an exact hyperbolic matrix and convert it back to a Schr\"odinger cocycle on a smaller strip \cite{Avila2015,AJ2011}. The cone criterion and the strip estimates allow us to truncate the
potential perturbation so that the gap stays open and the truncated
perturbation tends to zero in \(X_h\). 
Because this argument perturbs all Fourier modes at once and the truncation degree may grow when $\beta(\alpha)>0$, it does not directly give prevalence, that is why we consider the single-mode perturbation in Section~\ref{open}.

\section{Preliminaries and resonant normal form}

Denote the spectral norm on matrices by $\|\cdot\|$, $\|F\|_\gamma=\sup_{x\in\T_\gamma}\|F(x)\|$, $\|F\|_0=\sup_{x\in\T}\|F(x)\|$, and $\avg{F}=\int_{\T}F(x)\,dx$. Set
\[
I_2=\begin{pmatrix} 1 & 0 \\ 0 & 1 \end{pmatrix}, \quad
J=\begin{pmatrix} 0 & -1 \\ 1 & 0 \end{pmatrix}, \quad
\mathfrak L=\begin{pmatrix} 0 & 1 \\ 0 & 0 \end{pmatrix}, \quad
R_\theta=\begin{pmatrix} \cos 2\pi\theta & -\sin 2\pi\theta \\ \sin 2\pi\theta & \cos 2\pi\theta \end{pmatrix}.
\]
The iterates of a cocycle $(\alpha,A)$ take the form $(\alpha,A)^n=(n\alpha,A_n)$, where $A_0(x)=I_2$ and
\[
A_n(x)=A(x+(n-1)\alpha)\cdots A(x+\alpha)A(x) \quad (n\ge 1).
\]

\subsection{Projective action and (projective) rotation number}
We briefly recall some necessary facts from \cite{AYZ2024}. Identify the real projective line $\R\PP^1$ with $\R/\Z$ by the map $\Lambda_\theta=\begin{pmatrix}\cos\pi\theta\\ \sin\pi\theta\end{pmatrix}\mapsto\theta$. Given $A\in\SL(2,\R)$, we denote by $\theta\mapsto A\cdot\theta$ the projective action $\R/\Z\to\R/\Z$, and write $A\cdot\theta=\theta+\phi(\theta)$ for an analytic lift $\phi\equiv\phi[A]:\R/\Z\to\R$; two different choices of $\phi$ differ by an integer.

For $\alpha\in\R\setminus\Q$ and $A\in C^0(\T,\SL(2,\R))$ homotopic to the identity, choose $\phi[A(x)]$ continuously in $x$. The (projective) fibered rotation number is given by
\begin{equation}\label{eq:rot-def}
\rho(\alpha,A)=\lim_{n\to\infty}\frac{1}{n}\sum_{j=0}^{n-1}\phi[A(x+j\alpha)](A_j(x)\Lambda_\theta)\pmod{\Z},
\end{equation}
which is independent of $x$ and $\Lambda_\theta$~\cite{LW2025}.

For $\bar B\in C^0(\T,\PSL(2,\R))$ (lifted to $B\in C^0(2\T,\SL(2,\R))$ with $B(x+1)=\pm B(x)$), write $\deg\bar B=m\in\Z$ if $B$ is homotopic on $2\T$ to $x\mapsto R_{mx/2}$. 
Under conjugation by $\bar B$, for any $\bl\in\Z$, we have
\begin{equation}\label{eq:rot-conj}
\rho(\alpha,(-1)^{\bl}\bar B(\cdot+\alpha)^{-1}A\bar B)
=\rho(\alpha,A)-\alpha\deg\bar B\pmod{\Z}.
\end{equation}

For any continuous one-parameter family $A(t)\in C^0(\mathrm{I},\SL(2,\R))$ on an interval $\mathrm{I}\subset\R$, one may choose $\phi^t(\Lambda_\theta)\equiv\phi[A(t)](\Lambda_\theta)$ depending continuously on $t\in\mathrm{I}$ (since $A(t)$ is homotopic to the identity on $\mathrm{I}$). If further $A(t)\in C^1(\mathrm{I},\SL(2,\R))$, then $\phi^t$ is $C^1$ and $\partial_t\phi^t$ is independent of the choice of lift. We have the following derivative formula.

\begin{lemma}[{\cite[Lemma~5.7]{LXZ2026}}]\label{lem:phase-deriv}
Let $A(t)\in C^1(\mathrm{I},\SL(2,\R))$. For every $\Lambda_\theta\in\R\PP^1$,
\begin{equation}\label{eq:phase-deriv}
\partial_t\phi[A(t)](\Lambda_\theta)
=-\frac{1}{\pi}\frac{\Lambda_\theta^\top A(t)^\top J\,\partial_t A(t)\,\Lambda_\theta}{\|A(t)\Lambda_\theta\|^2}.
\end{equation}
\end{lemma}

For the Schr\"odinger cocycle $(\alpha,S_E^v)$, under a canonical normalization, the rotation number admits a nonincreasing lift in $[0,1]$ related to the IDS by
\begin{equation}\label{eq:ids-rot}
\rho(\alpha,S_E^v)=1-N_{v,\alpha}(E)\in[0,1].
\end{equation}
In particular, $N_{v,\alpha}(E)\equiv\bk\alpha\pmod{\Z}$ is equivalent to $\rho(\alpha,S_E^v)\equiv -\bk\alpha\pmod{\Z}$. Moreover, the two-step iterate $(S_E^v)_2(x)$ is \emph{monotonic} in the sense that
\begin{equation}\label{eq:Schro-mono}
((S_E^v)_2(x))^\top J\,\partial_E (S_E^v)_2(x)
=S_E^v(x)^\top S_E^v(x)>0
\end{equation}
uniformly in $x\in\T$.

\subsubsection*{Gap opening criterion}
Recall that $E\notin\Sigma_{v,\alpha}$ if and only if $(\alpha,S_E^v)$ is uniformly hyperbolic \cite{Johnson1986}. Combining \eqref{eq:rot-conj} with \eqref{eq:ids-rot} gives the standard conefield criterion for gap opening: let $\bk\in\Z\setminus\{0\}$ and $C(x)=(-1)^{\bl}\bar B(x+\alpha)^{-1}S_E^v(x)\bar B(x)$ with $\bar B\in C^0(\T,\PSL(2,\R))$ and $\deg\bar B=-\bk$. If for some continuous lift $\phi[C(x)]$ and some $m\ge 1$, the $m$-step map $\theta\mapsto\theta+\phi[C_m(x)](\Lambda_\theta)$, where $\phi[C_m(x)](\Lambda_\theta)=\sum_{j=0}^{m-1}\phi[C(x+j\alpha)](C_j(x)\Lambda_\theta)$, maps an interval $[\theta_-,\theta_+]$ of length $0<\theta_+-\theta_-<1$ into $(\theta_-,\theta_+)$ for every $x\in\T$, then $(\alpha,C)$ is uniformly hyperbolic with $\rho(\alpha,C)=0\pmod{\Z}$, and hence $E\in\operatorname{int}G_\bk(v,\alpha)$.

\section{Opening the gap}\label{open}

To treat both $\beta(\alpha)=0$ and $\beta(\alpha)>0$ uniformly, we recall the following quantitative  normal form stated in \cite{LXZ2026} (essentially contained in \cite{AYZ2024}).

\begin{theorem}\label{thm:normal}
Let $\alpha\in\R\setminus\Q$, $A\in C^\omega_h(\T,\SL(2,\R))$, and $\bk\in\Z$. Suppose $(\alpha,A)$ is subcritical and $\bl=\rho(\alpha,A)+\bk\alpha\in\Z$.\footnote{Here we take $\rho(\alpha,A)$ to be twice a real lift of the canonical fibered rotation number \cite{AYZ2024}.} Then there exist $0<\gamma<h$, $\kappa>0$, a subsequence of continued-fraction denominators $(q_n)$, conjugacies $\bar B_{q_n}\in C^\omega_\gamma(\T,\PSL(2,\R))$ with $\deg\bar B_{q_n}=-\bk$, constants $c_{q_n}\in[-1,1]$, and $F_{q_n}\in C^\omega_\gamma(\T,\mathrm{Mat}_2(\R))$, such that
\begin{equation}\label{eq:normal-form}
(-1)^{\bl}\bar B_{q_n}(x+\alpha)^{-1}A(x)\bar B_{q_n}(x)=I_2+c_{q_n}\mathfrak L+F_{q_n}(x),
\end{equation}
with the quantitative estimates
\[
\|\bar B_{q_n}\|_\gamma\le e^{o(q_n)},
\quad \|F_{q_n}\|_\gamma\le e^{-\kappa q_n}
\]
for sufficiently large $n$. Moreover, when $\beta(\alpha)=0$, one may take fixed $\bar B$, $c\in[-1,1]$, and $F_{q_n}\equiv 0$.
\end{theorem}

Throughout this section, we assume that $G_\bk(v,\alpha)=\{E_0\}$ with $\bk\ne 0$ and $E_0$ subcritical, and let $\gamma,\kappa,(q_n),\bar B_{q_n},c_{q_n},F_{q_n}$ be given by Theorem~\ref{thm:normal} for $(\alpha,S_{E_0}^v)$.  We need the following quantitative criterion of gap opening:

\begin{proposition}\cite{AYZ2024}\label{lem:shear}
Let $v\in C^\omega_h(\T,\R)$, $\bk\in\Z\setminus\{0\}$, and $E_0\in G_\bk(v,\alpha)$. Suppose there exist $\bar B\in C^0(\T,\PSL(2,\R))$ with $\deg\bar B=-\bk$, $\bl\in\Z$, $c\in[-1,1]$, and $F\in C^0(\T,\mathrm{Mat}_2(\R))$ such that
\[
(-1)^{\bl}\bar B(x+\alpha)^{-1}S_{E_0}^v(x)\bar B(x)=I_2+c\mathfrak L+F(x).
\]
There exist constants $C_0\ge 1$ and $c_0>0$, depending only on $\|v\|_0$ and $|E_0|$, such that:
\begin{enumerate}
 \item If $|c|>C_0\|\bar B\|_0^4\|F\|_0$, then the $\bk$-th gap is open and
 \[
|G_\bk(v,\alpha)|\ge c_0\|\bar B\|_0^{-2}|c|.
 \]
 Therefore, if $|G_\bk(v,\alpha)|=0$, then $|c|\le C_0\|\bar B\|_0^4\|F\|_0$.
 \item If $c=0$ and $F\equiv 0$, then $G_\bk(v,\alpha)=\{E_0\}$.
\end{enumerate}
\end{proposition}

\begin{remark}
   The result is essentially a refinement of the generalized Moser--P\"oschel argument \cite[Proposition~5.1]{AYZ2024}. For completeness, we give an independent proof in Appendix~\ref{gap-open}, following the projective cone argument of \cite[Section~9.4]{LXZ2026}.
\end{remark}

Since $|G_\bk(v,\alpha)|=0$, Proposition~\ref{lem:shear}(1) gives $|c_{q_n}|\le C_0\|\bar B_{q_n}\|_0^4\|F_{q_n}\|_0\le e^{-\kappa q_n+o(q_n)}$. Setting $\widetilde F_{q_n}=c_{q_n}\mathfrak L+F_{q_n}$ and $\kappa'=\kappa/2$, we obtain, for all sufficiently large $n$,
\begin{equation}\label{eq:start-id}
(-1)^{\bl}\bar B_{q_n}(x+\alpha)^{-1}S_{E_0}^v(x)\bar B_{q_n}(x)=I_2+\widetilde F_{q_n}(x),
\quad \|\bar B_{q_n}\|_\gamma\le e^{o(q_n)},
\quad \|\widetilde F_{q_n}\|_\gamma\le e^{-\kappa' q_n}.
\end{equation}
In what follows, we fix a sufficiently large $n$ and omit the subscript $q_n$ for simplicity, writing $q=q_n$, $\bar B=\bar B_{q_n}$, and $\widetilde F=\widetilde F_{q_n}$.

\subsection{Moser--P\"oschel argument revisited}
Write $\bar B(x)=\begin{pmatrix} b_{11}(x) & b_{12}(x)\\ b_{21}(x) & b_{22}(x)\end{pmatrix}$. Keep $E_0$ fixed and perturb the potential, taking $v_t=v+tf$ with $f\in C^\omega_h(\T,\R)$. By a standard Moser--P\"oschel computation \cite{MP1984}, we have
\begin{equation}\label{eq:pert-exact}
(-1)^{\bl}\bar B(x+\alpha)^{-1}S_{E_0}^{v+tf}(x)\bar B(x)
=(I_2+\widetilde F(x))(I_2+tP_f(x)),
\end{equation}
where 
\begin{equation}\label{eq:P-def}
P_f(x)=f(x)\begin{pmatrix} -b_{11}(x)b_{12}(x) & -b_{12}(x)^2 \\ b_{11}(x)^2 & b_{11}(x)b_{12}(x) \end{pmatrix}\in C^\omega_\gamma(\T,\mathfrak{sl}(2,\R)).
\end{equation}

In the standard Moser--P\"oschel procedure \cite{MP1984,Puig2006},
one step of averaging reduces \eqref{eq:pert-exact} to the leading constant cocycle $e^{t\avg{P_f}}=I_2+t\avg{P_f}+O(t^2)$, which is hyperbolic if $\det\avg{P_f}<0$ and elliptic if $\det\avg{P_f}>0$. Taking the average gives
\[
\avg{P_f}=JM_f,
\quad
M=\begin{pmatrix} \avg{b_{11}^2} & \avg{b_{11}b_{12}} \\ \avg{b_{11}b_{12}} & \avg{b_{12}^2} \end{pmatrix},
\quad
M_f=\begin{pmatrix} \avg{fb_{11}^2} & \avg{fb_{11}b_{12}} \\ \avg{fb_{11}b_{12}} & \avg{fb_{12}^2} \end{pmatrix},
\]
and hence $\det\avg{P_f}=\det M_f$. We obtain the lower bounds on $M$ and $-\det M_f$ from the following lemma, whose proof is in analogy with \cite[Lemma~4.1]{AYZ2024}.

\begin{lemma}\label{lem:gram-mode}
The following estimates hold:
\begin{enumerate}
 \item The matrix $M$ satisfies
 \begin{equation}\label{eq:M-bounds}
(16\|\bar B\|_\gamma^2)^{-1}I_2\le M\le \|\bar B\|_\gamma^2 I_2.
 \end{equation}
 \item There exist a constant $C_\gamma>0$ depending only on $\gamma$, and a real Fourier mode $f(x)=\cos(2\pi jx)$ or $\sin(2\pi jx)$ with $1\le j\le N=\lceil C_\gamma(1+\log\|\bar B\|_\gamma)\rceil$, such that
 \[
-\det M_f\ge \det M/8N.
 \]
\end{enumerate}
\end{lemma}

\begin{proof}
Let $K=\|\bar B\|_\gamma$. By \eqref{eq:start-id}, $K^2\|\widetilde F\|_0=o(1)$.
(1) Clearly $M\le K^2 I_2$. For the lower bound, argue as in \cite[Lemma~4.1(1)]{AYZ2024} with $\bar B O$, $O\in\mathrm{SO}(2)$.

(2) For $j\ge 1$, write $f_j(x)=\cos(2\pi jx)$ and $g_j(x)=\sin(2\pi jx)$. Applying Parseval's identity to both sides of $\avg{b_{11}^2 b_{12}^2}=\avg{(b_{11}b_{12})^2}$ then gives
\begin{align*}
0&=\det M+2\sum_{j\ge 1}\big(\det M_{f_j}+\det M_{g_j}\big).
\end{align*}
Note that $\|M_{f_j}\|,\|M_{g_j}\|\le CK^2 e^{-2\pi\gamma j}$, and by \eqref{eq:M-bounds}, $\det M\ge (16K^2)^{-2}$. Taking $C_\gamma>0$ large enough, we have $\sum_{j>N}(|\det M_{f_j}|+|\det M_{g_j}|)\le \det M/4$ for $N=\lceil C_\gamma(1+\log K)\rceil$, so
\[
-\sum_{j=1}^N\big(\det M_{f_j}+\det M_{g_j}\big)\ge \det M /4.
\]
Thus one of the $2N$ modes $f_1,g_1,\ldots,f_N,g_N$ satisfies $-\det M_f\ge \det M/(8N)$.
\end{proof}

\subsection{Averaging and quantitative gap opening}

\begin{proposition}\label{prop:opening}
Fix $0<\varepsilon<\kappa'/2$. Then for $q=q_n$ sufficiently large, with  $f$, $N$ as stated in Lemma~\ref{lem:gram-mode}, we have
\begin{equation}\label{eq:window-open}
E_0\in\operatorname{int}G_\bk(v+tf,\alpha)
\quad\text{for all } e^{-2\varepsilon q}\le |t|\le e^{-\varepsilon q}.
\end{equation}
\end{proposition}

\begin{proof}
Set $K=\|\bar B\|_\gamma\le e^{o(q)}$ (so $N=\lceil C_\gamma(1+\log K)\rceil=o(q)$) and $P=P_f$. Since $\|f\|_\gamma\le e^{2\pi\gamma N}=e^{o(q)}$, \eqref{eq:P-def} gives \(
\|P\|_\gamma\le e^{o(q)}
\).

Write $P(x)=\avg{P}+\sum_{0<|j|<q}\widehat P(j)e^{2\pi ijx}+R(x)$. Solving $X(x+\alpha)-X(x)=P(x)-\avg{P}-R(x)$, we have
\(
X(x)=\sum_{0<|j|<q}\frac{\widehat P(j)}{e^{2\pi ij\alpha}-1}e^{2\pi ijx}.
\)
 Note $e^{tX}\in C^\omega (\T,\mathrm{SL}(2,\R))$. For $0<|j|<q=q_n$, we have $|e^{2\pi ij\alpha}-1|\ge 4\|q_{n-1}\alpha\|_{\T}>2/q$. By $\|\widehat P(j)\|\le \|P\|_\gamma e^{-2\pi\gamma|j|}$, it follows that
\[
\|X\|_0\le e^{o(q)}, \qquad \|R\|_0\le e^{-2\pi\gamma q+o(q)}.
\]

Now let
\[
A_t(x)=e^{-tX(x+\alpha)}(I_2+\widetilde F(x))(I_2+tP(x))e^{tX(x)}.
\]
Observe that $I_2+tP(x)=e^{tP(x)}$ because $P(x)^2=0$. For $e^{-2\varepsilon q}\le |t|\le e^{-\varepsilon q}$, both $|t|\|X\|_0$ and $|t|\|P\|_0$ are at most $e^{-\varepsilon q+o(q)}$, while $\|\widetilde F\|_0\le e^{-\kappa' q}$. By the Baker-Campbell-Hausdorff formula,
\[
A_t(x)=\exp(t\avg{P}+\widetilde E_t(x)), \quad \|\widetilde E_t\|_0\le e^{o(q)}(e^{-\kappa' q}+|t|e^{-2\pi\gamma q}+t^2).
\]
By Lemma~\ref{lem:gram-mode}, $\det M_f<0$, so we may choose $O\in\mathrm{SO}(2)$ with $O^{-1}M_f O=\diag(p,-r)$, where $p,r>0$. We have $pr=-\det M_f\ge\det M/(8N)$ and, by $-M\le M_f\le M$, $\max(p,r)=\|M_f\|\le\|M\|\le K^2$. The above estimate then gives $\|\widetilde E_t\|_0=o(|t|\min(p,r))$ uniformly. Since $\avg{P}=JM_f$, we obtain
\[
O^{-1}A_t(x)O
=\exp\!\left(t\begin{pmatrix}0&r\\p&0\end{pmatrix}+O^{-1}\widetilde E_t(x)O\right)
=\begin{pmatrix}1&t r\\t p&1\end{pmatrix}+o(|t|\min(p,r)).
\]
Since $\deg(\bar B e^{tX}O)=-\bk$, \eqref{eq:window-open} follows by the gap opening criterion in Section~2.1.
\end{proof}

\section{Proof of main results}

\subsection{Prevalence of gap opening}
To construct our witness measure $\mu$ on $C^\omega_h(\T,\R)$, let $\Omega=[-1,1]^{\N\times\{1,2\}}$ be equipped with the product normalized Lebesgue measure $\PP$, and consider the map $W:\Omega\to C^\omega_h(\T,\R)$ defined by
\begin{equation}\label{eq:witness}
W(\xi,\eta)(x)=\sum_{j\ge 1} r_j(\xi_j\cos(2\pi jx)+\eta_j\sin(2\pi jx)),
\quad r_j=a_0 e^{-bj},
\end{equation}
where $b>2\pi h$ and $a_0>0$. Since $b>2\pi h$, the series \eqref{eq:witness} converges uniformly on $\Omega$ in $C^\omega_h(\T,\R)$, so $W$ is continuous and its pushforward $\mu=W_*\PP$ (i.e., $\mu(E)=\PP(W\in E)$) is a compactly supported Borel probability measure on $C^\omega_h(\T,\R)$.

\begin{theorem}\label{thm:main}
For every $\alpha\in\R\setminus\Q$ and every $h>0$, there exists a Borel set $\mathcal B_\alpha\subset C^\omega_h(\T,\R)$ containing every potential that has a collapsed gap at a subcritical energy, such that for every choice of $b>2\pi h$ and $a_0>0$ in \eqref{eq:witness},
\[
\mu(\mathcal B_\alpha-v_0)=\PP(v_0+W\in\mathcal B_\alpha)=0 \quad \text{for all } v_0\in C^\omega_h(\T,\R).
\]
\end{theorem}
\begin{proof}
Recall from \cite[Lemma~9.1]{LXZ2026} that the gap endpoints $E_\bk^\pm$ are $1$-Lipschitz in $\|\cdot\|_0$: if $\|v-w\|_0\le\epsilon$, then $N_{v,\alpha}(E-\epsilon)\le N_{w,\alpha}(E)\le N_{v,\alpha}(E+\epsilon)$, and thus $|E_\bk^\pm(v)-E_\bk^\pm(w)|\le\epsilon$. In particular, $|G_\bk(v,\alpha)|$ is continuous on $C^\omega_h(\T,\R)$, and the set
\[
Z_\bk=\{v\in C^\omega_h(\T,\R) : |G_\bk(v,\alpha)|=0\}
\]
is closed.

\begin{lemma}\label{lem:section}
Let $ A\subset C^\omega_h(\T,\R)$ be a Borel set. 
Suppose $f\in C^\omega_h(\T,\R)\setminus\{0\}$ and $0<\delta<\Delta$ satisfy
$$
v\in A, \quad \delta\le |t|\le\Delta \quad\Longrightarrow \quad v+tf\notin A.
$$
Then for every $w\in C^\omega_h(\T,\R)$ and every $r\ge\Delta$,
\[
\frac{1}{2r}|\{u\in[-r,r]: w+uf\in A\} | \leq \frac{2\delta}{\Delta},
\]
where $|\cdot|$ denotes the Lebesgue measure. \end{lemma}

\begin{proof}
Let $E=\{u\in[-r,r] : w+uf\in A\}$. Fix any interval $I$ of length $\Delta$. If $u_1,u_2\in E\cap I$, then $|u_1-u_2|\le\Delta$. We can't have $\delta\le |u_1-u_2|\le\Delta$: otherwise, $t=u_2-u_1$ gives $w+u_2f=(w+u_1f)+tf\notin A$, contradicting $w+u_2f\in A$. 
Thus we have $|u_1-u_2|<\delta$ for all $u_1,u_2\in E\cap I$, and therefore 
$|E\cap I|\le\delta$. 
Now cover $[-r,r]$ by $\lceil 2r/\Delta\rceil\le 2r/\Delta+1$ intervals of length $\Delta$.  Since $r\ge\Delta$, we get $|E|\le (2r/\Delta+1)\delta\le 4r\delta/\Delta$.
\end{proof}

Now let's finish the proof of Theorem~\ref{thm:main}.
Fix $\bk\in\Z\setminus\{0\}$ and $m\ge 1$. For $n\ge 2$, set $\delta_n=e^{-2q_n/m}$ and $\Delta_n=e^{-q_n/m}$. For each integer $L\ge 1$, let $\mathcal F_{L,n}$ be the collection of all modes $\cos(2\pi jx)$ and $\sin(2\pi jx)$ with $1\le j\le q_n/L$ (so $\#\mathcal F_{L,n}\le 2q_n$), and for $f\in\mathcal F_{L,n}$, put
\[
A_{\bk,m,n,f}=Z_\bk\cap\left\{v\in C^\omega_h(\T,\R) : \min_{\delta_n\le |t|\le\Delta_n}|G_\bk(v+tf,\alpha)|>0\right\}.
\]
Define the Borel set
\[
\mathcal B_\alpha=\bigcup_{\bk\ne 0}\bigcup_{m\ge 1}\bigcap_{L\ge 1}\limsup_{n\to\infty}\bigcup_{f\in\mathcal F_{L,n}} A_{\bk,m,n,f}.
\]

Fix $b>2\pi h$, $a_0>0$, and $v_0\in C^\omega_h(\T,\R)$. For each $\bk\ne 0$ and $m\ge 1$, choose an integer $L>bm$. Since $b/L<1/m$, there exists $n_0\ge 2$ such that for all $n\ge n_0$ and all $1\le j\le q_n/L$,
\[
r_j=a_0 e^{-bj}\ge a_0 e^{-(b/L)q_n}\ge e^{-q_n/m}=\Delta_n.
\]
Notice that if $v\in A_{\bk,m,n,f}$ and $\delta_n\le |t|\le\Delta_n$, then $v+tf\notin Z_\bk$, hence $v+tf\notin A_{\bk,m,n,f}$. For any $n\ge n_0$ and any $f\in\mathcal F_{L,n}$ of frequency $j$, write $w=v_0+W-uf$, where $u=r_j\xi_j$ (if $f(x)=\cos(2\pi jx)$) or $u=r_j\eta_j$ (if $f(x)=\sin(2\pi jx)$) is uniform on $[-r_j,r_j]$ and independent of $w$. Applying Lemma~\ref{lem:section} (with $r=r_j\ge\Delta_n$) for each fixed realization of $w$, integrating over the rest coordinates, Fubini's theorem then gives
\[
\PP(v_0+W\in A_{\bk,m,n,f})\le\frac{2\delta_n}{\Delta_n}=2e^{-q_n/m}.
\]
Since $q_n$ is strictly increasing for $n\ge 2$, we have
\[
\sum_{n\ge n_0}\sum_{f\in\mathcal F_{L,n}}\PP(v_0+W\in A_{\bk,m,n,f})
\le 4\sum_{n\ge n_0} q_n e^{-q_n/m}
\le 4\sum_{q=1}^{\infty} q e^{-q/m}<\infty.
\]
By Borel-Cantelli, $\PP(v_0+W\in\limsup\limits_{n\to\infty}\bigcup\limits_{f\in\mathcal F_{L,n}} A_{\bk,m,n,f})=0$, and hence $\PP(v_0+W\in\mathcal B_\alpha)=0$.

Now suppose $G_\bk(v,\alpha)=\{E_0\}$ with $\bk\ne 0$ and $E_0$ subcritical. Choose $m\ge 1$ with $1/m<\kappa'/2$, where $\kappa'$ is from Proposition~\ref{prop:opening}. Along the subsequence $(q_n)$ described in Theorem~\ref{thm:normal}, Proposition~\ref{prop:opening} gives every large $n$, a mode $f_n$ of frequency $1\le j_n\le N_n=o(q_n)$ such that $v\in A_{\bk,m,n,f_n}$. For each $L\ge 1$, since $j_n=o(q_n)$, we have $j_n\le q_n/L$ (so $f_n\in\mathcal F_{L,n}$), hence $v\in\bigcup_{f\in\mathcal F_{L,n}} A_{\bk,m,n,f}$ for infinitely many $n$. Thus, $v\in\mathcal B_\alpha$.
\end{proof}

\subsection*{Proof of Theorem~\ref{thm:intro-dry}}
Let $\mathcal  E\subset X_h$ be the set of potentials with no collapsed gap at any subcritical energy. Prevalence follows from Theorem~\ref{thm:main}, so in particular $\mathcal E$ is dense in $X_h$. For each $\bk\in\Z\setminus\{0\}$, let $\mathcal S_{h,\bk}$ be the set of $v\in X_h$ for which every energy in $G_\bk(v,\alpha)\cap\Sigma_{v,\alpha}=\{E_\bk^-(v),E_\bk^+(v)\}$ is subcritical. By continuity of the Lyapunov exponent, quantization of acceleration \cite{Avila2015}, and $1$-Lipschitz continuity of $E_\bk^\pm$, $\mathcal S_{h,\bk}$ is open in $X_h$, hence $F_\sigma$. Since $Z_\bk=\{v\in X_h : |G_\bk(v,\alpha)|=0\}$ is closed, each $Z_\bk\cap\mathcal S_{h,\bk}$ is $F_\sigma$, and therefore
\[
X_h\setminus \mathcal E=\bigcup_{\bk\ne 0}(Z_\bk\cap\mathcal S_{h,\bk})
\]
is $F_\sigma$. Thus $\mathcal E$ is a dense $G_\delta$ subset of $X_h$.\qed

\subsection*{Proof of Theorem \ref{thm:intro-cantor} and Corollary \ref{cor:intro-smooth}}
Let $v\in \mathcal E$, where $\mathcal E\subset X_h$ is as in the proof of Theorem~\ref{thm:intro-dry}. By Avila's global theory \cite{Avila2015}, $\Sigma_{v,\alpha}$ splits into the relatively open subcritical and supercritical parts together with the critical part of zero Lebesgue measure. Since $v\in \mathcal  E$ and $\{\bk\alpha\}_{\bk\ne 0}\pmod{\Z}$ is dense, the subcritical part contains no interval, and by \cite{GJY2026} the supercritical part contains no interval either; hence $\Sigma_{v,\alpha}$ has empty interior and is a Cantor set. Set $\mathcal C=\{v\in X_h : \Sigma_{v,\alpha}\text{ is a Cantor set}\}$. we have $\mathcal E\subset \mathcal C$, so $\mathcal C$ is prevalent (hence dense) by Theorem~\ref{thm:intro-dry}. Since $\mathcal C=\bigcap_{a<b,\,a,b\in\Q}\{v\in X_h : [a,b]\not\subset\Sigma_{v,\alpha}\}$ is $G_\delta$ (by $C^0$-continuity of the spectrum), $\mathcal C$ is a dense $ G_\delta$ subset of $X_h$. Density of $X_h$ in $C^k(\T,\R)$ gives Corollary~\ref{cor:intro-smooth}.\qed

\subsection{Another proof for genericity}\label{soft}

In this subsection, we give a softer proof of the Baire-typical statement. 
To prove that gap opening in the subcritical regime is Baire generic,
it suffices to show that any prescribed gap that collapses at a
subcritical energy can be opened by an arbitrarily small perturbation
in \(X_h\).

\begin{proposition}\label{prop:soft-dense}
Let $\alpha\in\R\setminus\Q$, $h>0$, and $\bk\in\Z\setminus\{0\}$. Suppose $v\in C^\omega_h(\T,\R)$ is non-constant and $E_0\in\Sigma_{v,\alpha}$ is a subcritical spectral energy with $N_{v,\alpha}(E_0)\equiv\bk\alpha\pmod{\Z}$. Then for every $\varepsilon>0$, there exists $v'\in C^\omega_h(\T,\R)$ with $\|v'-v\|_h<\varepsilon$ such that the $\bk$-th gap $G_\bk(v',\alpha)$ is open.
\end{proposition}

\begin{proof}
\textbf{Case 1.} If $|G_\bk(v,\alpha)|>0$, the $\bk$-th gap is already open and we take $v'=v$.

\medskip
\noindent\textbf{Case 2.} Suppose $|G_\bk(v,\alpha)|=0$. Fix a large $n$ in Theorem~\ref{thm:normal}, write $K=\|\bar B_{q_n}\|_\gamma\le e^{o(q_n)}$, and set $c_*=e^{-\kappa q_n/2}$ and $\zeta=\operatorname{sgn}(c_{q_n})$, with $\operatorname{sgn}(0)=1$. Define
\[
C_*=\begin{pmatrix}1&c_{q_n}+\zeta c_*\\ \zeta c_*&1+c_*(|c_{q_n}|+c_*)\end{pmatrix},
\qquad
A_*(x)=(-1)^{\bl}\bar B_{q_n}(x+\alpha)C_*\bar B_{q_n}(x)^{-1}.
\]
Next we convert the conjugated cocycle back to a Schr\"odinger form,  by the following result of Avila \cite[Theorem~18]{Avila2015}, see also Avila-Jitomirskaya \cite[Lemma~2.3]{AJ2011}.

\begin{theorem}\cite{Avila2015}\label{thm:schr-form}
Let $0<\gamma<h$, $E\in\R$, and let $v\in C^\omega_h(\T,\R)$ satisfy $E-v\not\equiv 0$. Then there exist $\varepsilon_0>0$ and $C(v)>0$ such that if $A\in C^\omega_\gamma(\T,\SL(2,\R))$ satisfies $\|A-S_E^v\|_\gamma<\varepsilon<\varepsilon_0$ on the closed $\gamma$-strip, then there exist $\tilde v\in C^\omega_\gamma(\T,\R)$ and $\tilde B\in C^\omega_\gamma(\T,\SL(2,\R))$ such that
\[
\tilde B(x+\alpha)^{-1}A(x)\tilde B(x)=S_E^{\tilde v}(x),
\]
with $\|\tilde v-v\|_\gamma\le C(v)\varepsilon$, $\|\tilde B-I_2\|_\gamma\le C(v)\varepsilon$, and $\deg\tilde B=0$.
\end{theorem}

For $n$ sufficiently large, $\|S_{E_0}^v-A_*\|_\gamma<\varepsilon_*:=4K^2c_*$, so Theorem~\ref{thm:schr-form} on $\T_\gamma$ gives $\tilde v\in C^\omega_\gamma(\T,\R)$ and $\tilde B\in C^\omega_\gamma(\T,\SL(2,\R))$ with $\|\tilde v-v\|_\gamma\le C(v)\varepsilon_*$, $\|\tilde B-I_2\|_\gamma\le 1/2$, $\deg\tilde B=0$, and
\[
(-1)^{\bl}\widehat B(x+\alpha)^{-1}S_{E_0}^{\tilde v}(x)\widehat B(x)=C_*,
\]
where $\widehat B=\tilde B^{-1}\bar B_{q_n}$ satisfies $\deg\widehat B=-\bk$ and $\|\widehat B\|_\gamma\le 2K$.

Let $w=\tilde v-v$ and let $w_M(x)=\sum_{|j| \le M} \widehat w(j)e^{2\pi ijx}$ with $M=\lceil C_1(1+\log K)\rceil=o(q_n)$. Clearly $w_M\in C^\omega_h(\T,\R)$. We can choose $C_1=C_1(\gamma,v)$ large enough so that
\[
\|w-w_M\|_0\le C_\gamma C(v)K^2c_* e^{-2\pi\gamma M}
\le\frac{1}{8} K^{-2}c_*.
\]
Let $v'=v+w_M\in C^\omega_h(\T,\R)$. Then
\[
 \big\|(-1)^{\bl}\widehat B(\cdot+\alpha)^{-1}S_{E_0}^{v'}\widehat B-C_*\big\|_0
 \le4K^2\|w-w_M\|_0\le c_*/2.
\]
By the gap opening criterion, $E_0\in\operatorname{int}G_\bk(v',\alpha)$.
On the other hand, for $n$ sufficiently large,
\[
\|v'-v\|_h=\|w_M\|_h
\le 4C(v)(2M+1)K^2c_* e^{2\pi hM}
=e^{-\kappa q_n/2+o(q_n)}<\varepsilon. \qedhere
\]
\end{proof}

	\appendix

\section{Proof of Proposition \ref{lem:shear}}\label{gap-open}

Keep $\bar B$ fixed as $E$ varies, and set $K=\|\bar B\|_0$. Define
\[
M^E(x)=(-1)^{\bl}\bar B(x+\alpha)^{-1}S_E^v(x)\bar B(x),
\]
and let $M_2^E(x)=M^E(x+\alpha)M^E(x)$. Choose the phase lift $\phi[M^{E_0}(x)](\Lambda_\theta)$ close to the one of $I_2+c\mathfrak L$ that fixes $\Lambda_0$, extend it continuously in $E$, and form the compatible lift $\phi[M_2^E(x)](\Lambda_\theta)$ as in Section~2.1.

By Lemma \ref{lem:phase-deriv},
\begin{equation}
\label{eq:two-speed}
-\partial_E\phi[M_2^E(x)](\Lambda_\theta)
=\frac{ \|S_E^v(x)\bar B(x)\Lambda_\theta\|^2}{\pi\|M_2^E(x)\Lambda_\theta\|^2}.
\end{equation}
When $|E-E_0|K^2\le 1$ and $\|F\|_0\le 1/10$, one has $\|M^E-M^{E_0}\|_0\le 1$. It follows that
\begin{equation}
\label{eq:two-bounds}
C^{-1}K^{-2}\le -\partial_E\phi[M_2^E(x)](\Lambda_\theta)\leq CK^2
\end{equation}
uniformly in $x\in\T$ and $\theta\in\R/\Z$, where $C\ge 1$ depends only on $\|v\|_0$ and $|E_0|$.

To prove (1), suppose $|c|>C_0 K^4\|F\|_0$, where $C_0\ge 10$ to be chosen below (thus $c\ne 0$ and $\|F\|_0<|c|/(C_0 K^4)\le 1/10$). Without loss of generality assume $c>0$ (the case $c<0$ is analogous, using $\{\Lambda_\theta:\theta\in[-1/4,0]\}$ and $E=E_0+\delta$), and consider the cone field $\mathcal{C}=\{\Lambda_\theta:\theta\in[0,1/4]\}$. For $(I_2+c\mathfrak L)^2=I_2+2c\mathfrak L$ we have $\phi[I_2+2c\mathfrak L](\Lambda_0)=0$ and
\[
\phi[I_2+2c\mathfrak L](\Lambda_{1/4})
=\frac{1}{\pi}\arctan\!\left(\frac{1}{1+2c}\right)-\frac{1}{4}\le -c_1 c
\]
for some absolute constant $c_1\in(0,1]$. At $E=E_0$, we have $M_2^{E_0}=I_2+2c\mathfrak L+O(\|F\|_0)$, so at both edges, the projective action of $M_2^{E_0}$ will differ from those of $I_2+2c\mathfrak L$ by at most $C_1\|F\|_0$ for an absolute constant $C_1\ge 1$.

Now set $C_0=\max(10,2C^2C_1/c_1)$; the assumption $c>C_0 K^4\|F\|_0$ then gives $C_1\|F\|_0<\frac{c_1}{2C^2}K^{-4}c$. Set $\delta=\frac{c_1}{2C}K^{-2}c$ and $E=E_0-\delta$. Since $\delta K^2=\frac{c_1}{2C}c<1$, \eqref{eq:two-bounds} holds on $[E,E_0]$. Integrating \eqref{eq:two-bounds}, we get uniformly in $x\in\T$,
\begin{align*}
\phi[M_2^E(x)](\Lambda_0)
&\ge C^{-1}\delta K^{-2}-C_1\|F\|_0
=\frac{c_1}{2C^2}K^{-4}c-C_1\|F\|_0>0,\\
\phi[M_2^E(x)](\Lambda_{1/4})
&\le -c_1 c+C\delta K^2+C_1\|F\|_0
=-\frac{c_1}{2}c+C_1\|F\|_0<0.
\end{align*}
Thus $M_2^E(x)$ maps $\mathcal{C}$ strictly into its interior, uniformly in $x$. By the gap opening criterion in Section~2.1, $E\in\operatorname{int}G_\bk(v,\alpha)$. Since $E_0\in G_\bk(v,\alpha)$ and $G_\bk(v,\alpha)$ is an interval, we have $[E,E_0]\subset G_\bk(v,\alpha)$, and therefore $|G_\bk(v,\alpha)|\ge \delta = c_0 K^{-2}c$ with $c_0=c_1/(2C)$. 

(2) is standard \cite{Puig2006}. Here we include a self-contained proof for completeness: when $c=0$ and $F\equiv 0$, we have $\phi[M_2^{E_0}]=0$, so \eqref{eq:two-bounds} gives $\rho(\alpha,M^{E_0+t})\ne 0\pmod{\Z}$ for all small $t\ne 0$. Hence $N_{v,\alpha}(E_0+t)\ne N_{v,\alpha}(E_0)$ for all small $t\ne 0$, and thus $G_\bk(v,\alpha)=\{E_0\}$.
\qed

\section*{Acknowledgements}  
Xianzhe Li was supported by NSF DMS-2052899, DMS-2155211, Simons
896624, and an AMS-Simons Travel Grant. Jiangong You and Qi Zhou were supported by NSFC grants (12531006, 12526201) and the Nankai Zhide Foundation.

\section*{AI statement}  
The Baire-genericity statement was announced and finished in early 2023 and cited in \cite[Remark~2.7]{DL}, while the prevalence argument was motivated by recent work \cite{LWWZ}. All mathematical ideas are our own; AI use was limited to checking details and editing. We take full responsibility for the manuscript.

\end{document}